\documentclass[12pt,reqno]{amsart}
\usepackage{etex}
\usepackage{amssymb,tikz-cd}
\usepackage{mathrsfs}
\usepackage{amsmath}
\usepackage{palatino}
\usepackage{bbm}
\usepackage{pdflscape}
\usepackage{mathrsfs}
\usepackage{cases}
\usepackage{epic}
\usepackage{amsfonts}
\usepackage{graphicx}
\usepackage{amssymb, upgreek}
\usepackage{bm}
\usepackage{latexsym,todonotes}
\usepackage{pdflscape}
\usepackage[all]{xy}
\usepackage{color}
\usepackage{colordvi}
\usepackage{multicol}
\usepackage[normalem]{ulem}
\usepackage[linktocpage=true]{hyperref}
\usepackage{hyperref}
\hypersetup{colorlinks,linkcolor=blue,urlcolor=cyan,citecolor=red}
\usepackage{pictex}
\usepackage{amscd}
\usepackage{latexsym}
\usepackage{amssymb}
\usepackage{eucal}
\usepackage{eufrak}
\usepackage{verbatim}

\newcommand{\CC}{\mathbb{C}}

\newcommand{\NN}{\mathbb{N}}

\newcommand{\ZZ}{\mathbb{Z}}

\newcommand{\cF}{\mathcal{F}}

\newcommand{\fg}{\mathfrak{g}}
\newcommand{\fgl}{\mathfrak{gl}}

\newcommand{\kk}{\mathbbm{k}}
\newcommand{\fq}{\mathfrak{q}}

\newcommand{\gl}{\mathfrak{gl}}

\newcommand{\fz}{\mathfrak{z}}

\newcommand{\even}{\mathrm{even}}

\newcommand{\Yq}{{\rm Y}(\mathfrak{q}_1)}

\DeclareMathOperator{\F}{F}

\DeclareMathOperator{\ad}{ad}

\DeclareMathOperator{\Char}{char}

\DeclareMathOperator{\End}{End}

\DeclareMathOperator{\gr}{gr}

\DeclareMathOperator{\Y}{Y}

\DeclareMathOperator{\HC}{HC}

\DeclareMathOperator{\U}{U}

\DeclareMathOperator{\sS}{S}

\numberwithin{equation}{section}
\newtheorem{Theorem}{Theorem}[section]
\newtheorem{Lemma}[Theorem]{Lemma}

\newtheorem{Proposition}[Theorem]{Proposition}
\newtheorem{Remark}[Theorem]{Remark}

\newtheorem*{thm*}{Theorem}
\newtheorem*{thm**}{Corollary}
\newtheorem*{thm***}{Theorem B}
\theoremstyle{remark}

\numberwithin{equation}{section}

\begin{document}
\title[Modular queer Yangian]{The $p$-center of the modular queer Yangian $\Yq$}
\author[Hao Chang \lowercase{and} Ruiying Hou]{Hao Chang \lowercase{and} Ruiying Hou}
\address[Hao Chang]{School of Mathematics and Statistics, Central China Normal University, Wuhan 430079, China}
\email{chang@ccnu.edu.cn}
\address[Ruiying Hou]{School of Mathematics and Statistics, Central China Normal University, Wuhan 430079, China}
\email{houry1998@163.com}
\date{\today}
\begin{abstract}
We determine the center of the queer Yangian $\Y(\mathfrak q_1)$
over a field of characteristic $p>2$. Using the RTT presentation,
we explicitly construct a family of $p$-central elements.
We show that these elements, together with the Harish-Chandra
center obtained from Nazarov's quantum Berezinian, freely
generate the center as a polynomial algebra.
\end{abstract}
\maketitle
%%%%%%%%%%%%%%%%%%%%%%%%%%%%%%%%%%%%%%%%%%%%%%%%%%%%%%%%%%%%%%%%%%%%%%%%%
%%%%%%%%%%%%%%%%%%%%%%%%%%%%%%%%%%%%%%%%%%%%%%%%%%%%%%%%%%%%%%%%%%%%%%%%%
%%%%%%%%%%%%%%%%%%%%%%%%%%%%%%%%%%%%%%%%%%%%%%%%%%%%%%%%%%%%%%%%%%%%%%%%%
\section{Introduction}
The Yangian $\Y(\mathfrak q_n)$ of the queer Lie superalgebra $\mathfrak q_n$ was introduced by Nazarov \cite{Na92, Na99}.
It is a deformation of the universal enveloping
algebra of a twisted current Lie superalgebra associated with
$\mathfrak{gl}_{n|n}$.
In characteristic zero, Nazarov \cite{Na99}
constructed a central series whose nonconstant even indexed
coefficients freely generate the center of $\Y(\mathfrak q_n)$.
In the particular case of $n=1$, Poletaeva and Serganova
obtained an alternative set of algebraically independent generators
for the center of $\Yq$ (see \cite[Lemma 5.1]{PS21}).
Subsequently, Nazarov \cite{Na22} introduced
the quantum Berezinian for $\Yq$, whose odd indexed coefficients
also freely generate its center (see \cite[Section VIII]{Na22}).
More recently, Chang and Hu \cite[Theorem~3.4 and Corollary~3.5]{CH26}
gave an explicit formula for Nazarov's quantum Berezinian in terms of
the generating series for the Poletaeva--Serganova central elements.

In positive characteristic, the centers of Yangians exhibit new phenomena originating from the restricted structure of the underlying current Lie algebras.
In \cite{BT18}, Brundan and Topley initiated the study of Yangians and shifted Yangians in positive characteristic.
They introduced the notion of the $p$-center of a modular Yangian and gave an explicit description of its center in terms of the Harish-Chandra center and the $p$-center.
In \cite{CH23}, the authors extended Brundan and Topley's construction
of the $p$-center to the modular super Yangian $Y_{m|n}$ associated
with the Lie superalgebra $\mathfrak{gl}_{m|n}$.
The main goal of this paper is to construct the $p$-center
of the modular queer Yangian $\Yq$ and to describe its center.
Unlike the Yangians considered in \cite{BT18,CH23}, the queer Yangian
is associated with a twisted current Lie superalgebra.
This distinction also leads to a different approach
to the construction of $p$-central elements.
We define the super Yangian $\Yq$
over an algebraically closed field of characteristic $p>2$
to be the associative superalgebra given by the usual RTT presentation in \cite{Na99}.
The constructions in \cite{BT18,CH23} use Drinfeld-type
presentations. Here we work directly with the RTT presentation of
$\Yq$. Write
\[
t_{ij}(u)=\delta_{ij}+\sum_{r\geq1}t_{ij}^{(r)}u^{-r},
\qquad i,j\in\{1,-1\},
\]
for its generating series, and define
\[
a(u):=1+\sum_{m\geq1}
\frac{t_{1,1}^{(2m)}}{[u(u+1)]^m}.
\]
We establish an exchange relation between $a(u)$ and the odd RTT
generator $t_{1,-1}^{(1)}$
(Proposition~\ref{prop:exchange-relation}) and show that every
coefficient of
\[
b(u):=a(u)a(u-1)\cdots a(u-p+1)
\]
is central in $\Yq$.

We briefly outline the strategy for describing $Z(\Yq)$.
Let $\mathfrak g$ be the twisted current Lie superalgebra
associated with $\mathfrak{gl}_{1|1}$. The loop filtration gives
$\gr\Yq\cong\U(\mathfrak g)$.
We first determine the
center of $\U(\mathfrak g)$, which is generated by the
central elements of $\mathfrak g$ and its $p$-center (Theorem \ref{thm:center of ug}).
The odd indexed coefficients of the quantum Berezinian lift
the former and generate the Harish-Chandra center
$Z_{\mathrm{HC}}(\Yq)$.
The elements $d_m$ defined in
\eqref{dm}, together with the coefficients $b^{(2np)}$
of $b(u)$, lift generators of the latter and generate the $p$-center
$Z_p(\Yq)$.
Comparing associated graded algebras, we show that
$Z(\Yq)$ is generated by $Z_{\mathrm{HC}}(\Yq)$ and
$Z_p(\Yq)$.
We also give free generators for these
algebras and describe their intersection
(Theorem~\ref{thm:center}).
An alternative choice of lifts for one family of
$p$-central generators is given in
Remark~\ref{rem:alternative-p-center}.

The article is organized as follows. In Section~\ref{sec:Preliminaries}, we recall the definitions of the twisted current Lie superalgebra $\mathfrak g$ and the modular queer Yangian $\Yq$, and determine the center of $\U(\mathfrak g)$. In Section~\ref{sec:center}, we construct the
Harish-Chandra center and the $p$-center of $\Yq$, and establish our main results on the structure of its center.

\bigskip
\emph{Throughout this paper, $\kk$ denotes an algebraically closed field of characteristic $\Char(\kk)=:p>2$.}
%%%%%%%%%%%%%%%%%%%%%%%%%%%%%%%%%%%%%%%%%%%%%%%%%%%%%%%%%%%%%%%%%%%%%%%%%%%%%%%%%%%%%%%%%%%%%%%%
\section{Preliminaries}
\label{sec:Preliminaries}
%%%%%%%%%%%%%%%%%%%%%%%%%%%%%%%%%%%%%%%%%%%%%%%%%%%%%%%%%%%%%%%%%%%%%%%%%%%%%%%%%%%%%%%%%%%%%%%%
\subsection{Twisted current Lie superalgebra}\label{Section:lie super q1}
Let the indices $i,j$ run through $\pm 1$.
We will write $\bar i=0$ if $i=1$ and $\bar i=1$ if $i=-1$.
Let $e_{i,j}\in\End\kk^{1|1}$ be the standard matrix unit.
We will also regard $e_{i,j}$ as generators of the Lie superalgebra $\gl_{1|1}$, and the parity of $e_{i,j}$ is defined via $\deg e_{i,j}=\bar i+\bar j$.

Let $\fgl_{1|1}[t]$ denote the {\it current superalgebra} $\fgl_{1|1}\otimes \kk[t]$.
When $x\in\fgl_{1|1}$ and $f\in\kk[t]$ we usually abbreviate $x\otimes f=xf\in\fgl_{1|1}[t]$.
The elements
\[
 \{e_{i,j}t^r;~i,j=\pm 1, r\geq 0\}
\]
make a basis of $\fgl_{1|1}[t]$.
An involutive automorphism of $\fgl_{1|1}$ is defined by
\begin{align}\label{pi}
\pi: e_{i,j}\mapsto e_{-i,-j}.
\end{align}
The involution $\pi$ can be extended to the current Lie superalgebra $\fgl_{1|1}[t]$ in the usual sense.
Then the {\it twisted} current Lie superalgebra is defined to be
\begin{align}\label{twist current Lie super g}
\fg:= \{x(t)\in\fgl_{1|1}[t];~\pi(x(t))=x(-t)\}.
\end{align}
It is easy to verify that $\fg$ has a basis consisting of the following four families of elements:
\begin{equation}\label{abmn+-}
\begin{aligned}
 a_{m,+}:=(e_{1,1}+e_{-1,-1})t^{2m},~m\geq 0;\quad  b_{n,+}:=(e_{1,1}-e_{-1,-1})t^{2n-1},~n\geq 1;\\
a_{m,-}:=(e_{1,-1}+e_{-1,1})t^{2m},~m\geq 0,\quad b_{n,-}:=(e_{1,-1}-e_{-1,1})t^{2n-1},~n\geq 1.
\end{aligned}
\end{equation}
The supercommutation relations are given by
\begin{align}\label{as-with}
[a_{s,-},b_{n,+}]=-2b_{s+n,-},~[a_{s,-},a_{m,-}]=2a_{s+m,+},~[a_{s,-},b_{n,-}]=0,~[b_{s,+},b_{n,-}]=2a_{s+n-1,-}.
\end{align}
Moreover, one can show by direct computation that the set $\{a_{m,+};\ m \geq 0\}$ forms a basis for the center $\fz(\fg)$ of $\fg$,
so that $\kk[a_{m,+};~m\geq 0]$ is a subalgebra of $Z(\fg)$.

Recall that $\fgl_{1|1}[t]$ is a restricted Lie superalgebra (see for example \cite[Section 2.3]{CH23}).
Moreover, the twisted current Lie superalgebra $\fg$ is a restricted subalgebra of $\fgl_{1|1}[t]$ with $p$-map defined on
the basis by the rule
\[
a_{m,+}^{[p]}=a_{m',+},\quad b_{n,+}^{[p]}=b_{n',+}~\text {with}~m':=mp~\text{and}~n':=np-\frac{p-1}{2}.
\]
Let $Z(\fg):=Z(\U(\fg))$ be the center of the universal enveloping algebra $\U(\fg)$.
Using the restricted structure, we can define the {\it $p$-center} $Z_p(\fg)$ to be the subalgebra of $Z(\fg)$ generated by $x^p-x^{[p]}$ for all $x\in \fg$ with $\deg x=0$.
Since the map $x\mapsto x^p-x^{[p]}$
is $p$-semilinear, we have that
\begin{align}\label{p-center}
Z_p(\fg)=\kk[a_{m,+}^p-a_{m',+}, b_{n,+}^p-b_{n',+};~m\geq 0, n\geq 1]
\end{align}
as a free polynomial algebra.

There is a filtration
\[
\U(\fg) = \bigcup_{r\geq 0} \F_r\U(\fg)
\]
defined by placing
$a_{m,+}, a_{m,-}$ in degree $2m+1$, $b_{n,+}, b_{n,-}$ in degree $2n$ respectively.
Then the associated graded algebra $\gr\U(\fg)$ is isomorphic to the symmetric algebra $\sS(\fg)$.
The adjoint action of $\fg$ on itself extends to actions on $\U(\fg)$ and the symmetric superalgebra $\sS(\fg)$ by derivations.
The invariant subalgebras are denoted by $\U(\fg)^\fg$ and $\sS(\fg)^\fg$, respectively.
It is clear that
\begin{equation}\label{grZgSgg}
\gr Z(\fg) \subseteq \sS(\fg)^{\fg}.
\end{equation}

\begin{Lemma}\label{S(g)g}
The invariant algebra $\sS(\fg)^{\fg}$ is freely generated by
\begin{equation}\label{eq:Sgggenerator}
\{a_{m,+};\ m \geq 0\} \cup \{b_{n,+}^p;\ n \geq 1\}.
\end{equation}
\end{Lemma}
\begin{proof}
The proof is essentially the same as \cite[Lemma 3.2]{BT18},
see also \cite[Lemma 2.1]{CH23}.
Note that all the elements in the set
$\{a_{m,+};\ m \geq 0\} \cup \{b_{n,+}^p;\ n \geq 1\}$
belong to $\sS(\fg)^{\fg}$,
and let $I(\fg)$ be the subalgebra of $\sS(\fg)^{\fg}$ generated by them.
Let
\[
B_0 := \{(b,n,+);~n \geq 1\}, \qquad
B_1 := \{(a,m,-);~m \geq 0\} \cup \{(b,n,-);~ n \geq 1\},
\]
and $B := B_0 \cup B_1$ for short.
It is easy to see that
\[
\sS(\fg) = \kk[a_{m,+};\ m \geq 0][b_{n,+};\ n \geq 1]
\otimes \Lambda[a_{m,-};~m \geq 0]
[b_{n,-};~n \geq 1],
\]
\[
I(\fg) = \kk[a_{m,+};~m \geq 0][b_{n,+}^p;~n \geq 1].
\]
Hence, $\sS(\fg)$ is free as an
$I(\fg)$-module with basis
\[
\left\{M_\omega:=\prod_{(b,n,+)\in B_0} b_{n,+}^{\omega(b,n,+)}\prod_{(a,m,-)\in B_1} a_{m,-}^{\omega(a,m,-)}\prod_{(b,n,-)\in B_1} b_{n,-}^{\omega(b,n,-)};~\omega\in\Omega\right\},
\]
where
\[
\Omega:=\left\{
\omega:B\to\NN;\quad
\begin{aligned}
&0\leq \omega(x)<p, \forall x\in B_0~\text{and}~\omega(x)\in\{0,1\}, \forall x\in B_1\\
&\omega(x)=0 \text{ for all but finitely many }x\in B
\end{aligned}
\right\}.
\]
To complete the proof of the lemma, we must show that
$\sS(\fg)^{\fg} \subseteq I(\fg)$.
To do this, take $f \in \sS(\fg)^{\fg}$ and write it as
\[
f = \sum_{\omega\in\Omega} c_\omega M_\omega
\]
for $c_\omega \in I(\fg)$, all but finitely many of which are zero.
Also fix a non-zero function $\omega$, we have to prove that $c_\omega = 0$.
Choose an integer $s \geq 1$ strictly larger than the index of every odd generator appearing in any
$M_\nu$	with $c_{\nu}\neq 0$.

Suppose first that $\omega(b,n,+)>0$ for some $(b,n,+)\in B_0$.
Using the Leibniz rule we see that
\[
\ad(a_{s,-})(f)=\sum\limits_{\nu\in\Omega}c_{\nu}\ad(a_{s,-})(M_\nu).
\]
By \eqref{as-with} and the choice of $s$,
the coefficient of
\[
  b_{s+n,-}b_{n,+}^{\omega(b,n,+)-1}\prod_{\substack{n'\neq n\\ (b,n',+)\in B_0}} b_{n',+}^{\omega(b,n',+)}\prod_{(a,m,-)\in B_1} a_{m,-}^{\omega(a,m,-)}\prod_{(b,n,-)\in B_1} b_{n,-}^{\omega(b,n,-)}
\]
in this expression is $\pm 2c_{\omega}\omega(b,n,+)$.
But also it must be zero since $f\in \sS(\fg)^{\fg}$.
As $\omega(b,n,+)$ is nonzero in $\kk$,
we conclude that $c_\omega=0$ as required.

We have proved that $c_\omega=0$ whenever
$\omega(b,n,+)>0$ for some $n\geq1$. Hence, we may assume that every
monomial occurring in $f$ is an exterior monomial in the odd generators
$a_{m,-}$ and $b_{n,-}$.

Suppose that $c_\omega\neq0$ and $\omega(a,m,-)=1$ for some $m\geq0$.
Consider $\ad(b_{s,+})(f)$. By
\[
[b_{s,+},a_{m,-}]=2b_{s+m,-},
\]
the ordered monomial obtained from $M_\omega$ by replacing
$a_{m,-}$ with $b_{s+m,-}$ occurs with coefficient $\pm2c_\omega$.
By the choice of $s$, the factor $b_{s+m,-}$ occurs in none of the
original monomials. Moreover, it can only be produced by applying
$\ad(b_{s,+})$ to $a_{m,-}$. Thus no other summand contributes to this
monomial. Since $\ad(b_{s,+})(f)=0$ and $p>2$, we obtain
$c_\omega=0$.

It remains to consider the case in which $M_\omega$ contains no
$a_{m,-}$ but contains $b_{n,-}$ for some $n\geq1$. By
\[
[b_{s,+},b_{n,-}]=2a_{s+n-1,-},
\]
the ordered monomial obtained from $M_\omega$ by replacing
$b_{n,-}$ with $a_{s+n-1,-}$ occurs in $\ad(b_{s,+})(f)$ with
coefficient $\pm2c_\omega$. Again, the choice of $s$ shows that this
monomial cannot arise from any other summand. Hence $c_\omega=0$.

Therefore $c_\omega=0$ for every nonzero $\omega$, so
$f=c_0\in I(\fg)$. Thus
\[
\sS(\fg)^{\fg}=I(\fg).
\]
Finally, the generators in \eqref{eq:Sgggenerator} are algebraically
independent, since they are distinct polynomial variables
$a_{m,+}$ together with the $p$th powers of the distinct polynomial
variables $b_{n,+}$. This completes the proof.
\end{proof}

\begin{Theorem}\label{thm:center of ug}
The center $Z(\fg)$ of $\U(\fg)$ is generated by $\{a_{m,+};\, m\geq 0\}$
and $Z_p(\fg)$.
In fact, $Z(\fg)$ is freely generated by
\begin{align}\label{generator of Zg}
\{a_{m,+};\, m\geq 0\} \cup \left\{b_{n,+}^p - b_{n',+};\, n\geq 1\right\}.
\end{align}
\end{Theorem}

\begin{proof}
The proof, which uses Lemma \ref{S(g)g} and \eqref{grZgSgg}, is similar to the proof of \cite[Theorem 3.4]{BT18}, and
will be skipped here.
\end{proof}

%%%%%%%%%%%%%%%%%%%%%%%%%%%%%%%%%%%%%%%%%%%%%%%%%%%%%%%%%%%%%%%%%%%%%%%%%%%%%%%%%%%%%%%%%%%%%%%%
%%%%%%%%%%%%%%%%%%%%%%%%%%%%%%%%%%%%%%%%%%%%%%%%%%%%%%%%%%%%%%%%%%%%%%%%%%%%%%%%%%%%%%%%%%%%%%%%
%%%%%%%%%%%%%%%%%%%%%%%%%%%%%%%%%%%%%%%%%%%%%%%%%%%%%%%%%%%%%%%%%%%%%%%%%%%%%%%%%%%%%%%%%%%%%%%%

\subsection{The super Yangian $\Yq$}\label{section:yangian}
The super Yangian $\Y(\fq_n)$ associated with the Lie superalgebra $\fq_n$ was introduced by Nazarov in \cite{Na92}.
In this paper, we only need the special case of $n=1$.
We define the modular super Yangian $\Yq$
using the same definition as over the complex field.
By definition,
$\Yq$ is an associative unital algebra over $\kk$ with a set of generators
\[
 t_{i,j}^{(r)},~\text{where}~ r=1,2,\dots~\text{and}~i,j=\pm 1.
\]
The $\ZZ_2$-grading of the algebra $\Yq$ is defined via $\deg t_{i,j}^{(r)}=\bar i+\bar j$.
To write down defining relations for these generators of $\Yq$,
we will use the formal power series in $u^{-1}$ with coefficients from $\Yq$,
\[
    t_{i,j}(u)=\delta_{i,j}+t_{i,j}^{(1)}u^{-1}+t_{i,j}^{(2)}u^{-2}+\cdots.
\]
Then for all possible indices $i,j,k,l$ we have the relations
\begin{align}\label{tijtkl relation}
&[t_{i,j}(u),t_{k,l}(v)](-1)^{\bar i\bar k+\bar i\bar l+\bar k\bar l}\\ \nonumber
=&\frac{t_{k,j}(u)t_{i,l}(v)-t_{k,j}(v)t_{i,l}(u)}{u-v}-\frac{t_{-k,j}(u)t_{-i,l}(v)-t_{k,-j}(v)t_{i,-l}(u)}{u+v}(-1)^{\bar k+\bar l}
\end{align}
in $\Yq[[u^{-1},v^{-1}]]$.
The square brackets above stand for the supercommutator.
For all indices $i, j$ we also have the relations
\begin{align}\label{tij-u=t-i-iu}
t_{i,j}(-u)=t_{-i,-j}(u).
\end{align}
Then these power series can be collected together into a single matrix
\[
    T(u):=\sum\limits_{i,j}e_{i,j}\otimes t_{i,j}(u)\in \End\kk^{1|1}\otimes \Yq[[u^{-1}]].
\]
We also denote the inverse matrix of $T(u)$ by  $T(u)^{-1}=\sum\limits_{i,j}e_{i,j}\otimes \tilde{t}_{i,j}(u)$.
Note that the relations \eqref{tijtkl relation} and \eqref{tij-u=t-i-iu} are equivalent to the following defining relations:
\begin{align}\label{eq:coefficient-rtt}
 &\Bigl(
 [t_{ij}^{(m+1)},t_{kl}^{(r-1)}]
 -[t_{ij}^{(m-1)},t_{kl}^{(r+1)}]
 \Bigr)(-1)^{\bar i\bar k+\bar i\bar l+\bar k\bar l}
 \notag\\
 ={}&t_{kj}^{(m)}t_{il}^{(r-1)}
 +t_{kj}^{(m-1)}t_{il}^{(r)}
 -t_{kj}^{(r-1)}t_{il}^{(m)}
 -t_{kj}^{(r)}t_{il}^{(m-1)} \notag\\
 &+(-1)^{\bar k+\bar l}
 \Bigl(
 -t_{-k,j}^{(m)}t_{-i,l}^{(r-1)}
 +t_{-k,j}^{(m-1)}t_{-i,l}^{(r)}
 +t_{k,-j}^{(r-1)}t_{i,-l}^{(m)}
 -t_{k,-j}^{(r)}t_{i,-l}^{(m-1)}
 \Bigr),
\end{align}
and
\begin{equation}\label{eq:coefficient-symmetry}
 t_{-i,-j}^{(r)}=(-1)^r t_{ij}^{(r)},
\end{equation}
where $m,r\geq 0$, $t_{ij}^{(0)}:=\delta_{ij}$,
and $t_{ij}^{(s)}:=0$ for all $s<0$.

Define the \textit{loop filtration} on $\Yq$
\begin{equation}\label{filtration}
 \Yq=\bigcup_{r\ge 0} \cF_r \Yq
\end{equation}
by setting $\deg t_{i,j}^{(r)}=r-1$, that is, $\cF_r \Yq$ is the span of all supermonomials of the form $t_{i_1,j_1}^{(r_1)}\cdots t_{i_m,j_m}^{(r_m)}$ with $(r_1-1)+\cdots+(r_m-1)\leq r$.
We denote the associated graded algebra by $\gr \Yq$.
By the PBW theorem \cite[Theorem 2.3]{Na99},
the assignment
\begin{align}\label{assign}
\gr_{r-1}t_{j,i}^{(r)}\mapsto -(-1)^{\bar i}(e_{i,j}t^{r-1}+e_{-i,-j}(-t)^{r-1})
\end{align}
gives rise to a superalgebra isomorphism $\gr\Yq\cong\U(\fg)$.

\begin{Lemma}
The following relations hold in $\Yq$:
\begin{align}
[t_{1,1}^{(2m)}, t_{1,1}^{(2n)}] &= 0,
\quad \text{for } m,n\geq 1; \label{eq:1}\\
[t_{1,1}^{(2m)}, t_{1,-1}^{(1)}] &= 2t_{1,-1}^{(2m)},
\quad \text{for } m\geq 1; \label{eq:2}\\
[t_{1,1}^{(2)}, t_{1,-1}^{(2m)}] &= 2t_{1,-1}^{(2m+1)} - t_{1,1}^{(2m)}t_{1,-1}^{(1)} - t_{1,-1}^{(1)} t_{1,1}^{(2m)},
\quad \text{for } m\geq 1;\label{eq:3}\\
[t_{1,-1}^{(1)}, t_{1,-1}^{(2m+1)}] &= -2t_{1,1}^{(2m+1)},
\quad \text{for } m\geq 0. \label{eq:4}
\end{align}
\end{Lemma}
\begin{proof}
These follow from the defining relations \eqref{eq:coefficient-rtt} and \eqref{eq:coefficient-symmetry}.
They were proved over $\CC$ in \cite[(6.9)]{PS16}, \cite[(5.5)]{PS21} and \cite[(11.2)-(11.4)]{Pol23}, the same proof works here.
\end{proof}

The following result has appeared in \cite[Lemma 5.1(3)]{PS21}.
Here we provide a proof.
\begin{Lemma}\label{lemma:yq generators}
The elements $t_{1,-1}^{(1)}$ and $\{t_{1,1}^{(2m)};~m>0\}$ generate $\Yq$.
\end{Lemma}
\begin{proof}
Let $A$ be the subalgebra of $\Yq$ generated by the given elements.
By relation \eqref{eq:coefficient-symmetry},
it suffices to show that $A$ contains the elements $t_{1,1}^{(r)}$ and $t_{1,-1}^{(r)}$ for all $r\geq 1$.
By definition, $t_{1,1}^{(2m)}\in A$ for all $m \geq 1$, and $t_{1,-1}^{(1)}\in A$.
Equation \eqref{eq:2} gives
\[
t_{1,-1}^{(2m)}=\frac{1}{2}[t_{1,1}^{(2m)}, t_{1,-1}^{(1)}]\in A.
\]
Furthermore, \eqref{eq:3} yields
\[
t_{1,-1}^{(2m+1)}=\frac{1}{2}
\bigl([t_{11}^{(2)}, t_{1,-1}^{(2m)}]+t_{1,1}^{(2m)}t_{1,-1}^{(1)}+t_{1,-1}^{(1)} t_{1,1}^{(2m)}\bigr)\in A.
\]
Hence $t_{1,-1}^{(r)}\in A$ for all $r\geq 1$.
Finally, it follows from \eqref{eq:4} that $t_{1,1}^{(2m+1)}\in A$ for all $m\geq 0$.
We conclude that
$t_{1,1}^{(r)}\in A$ for all $r\geq 1$.
\end{proof}
%%%%%%%%%%%%%%%%%%%%%%%%%%%%%%%%%%%%%%%%%%%%%%%%%%%%%%%
%%%%%%%%%%%%%%%%%%%%%%%%%%%%%%%%%%%%%%%%%%%%%%%%%%%%%%%
%%%%%%%%%%%%%%%%%%%%%%%%%%%%%%%%%%%%%%%%%%%%%%%%%%%%%%%
\section{The center of $\Yq$}
\label{sec:center}
In this section, we will describe the center of the Yangian $\Yq$, and give precise
formulas for the generators.
%%%%%%%%%%%%%%%%%%%%%%%%%%%%%%%%%%%%%%%%%%%%%%%%%%%%%%%
%%%%%%%%%%%%%%%%%%%%%%%%%%%%%%%%%%%%%%%%%%%%%%%%%%%%%%%
\subsection{Harish-Chandra center}\label{section:HC center}
We put
\begin{align}\label{c(u)}
 c(u)=\sum\limits_{r\geq 0}c^{(r)}u^{-r}:=t_{1,1}(u)\tilde{t}_{1,1}(-u).
\end{align}
The algebra generated by the coefficients $\{c^{(2r-1)};~r\geq 1\}$
will be denoted $Z_{\HC}(\Yq)$.
We call it the {\it Harish-Chandra center} of $\Yq$.
\begin{Lemma}\label{lemma:hc center}
The elements $c^{(2r-1)}$ lie in the center of $\Yq$.
Furthermore, we have that $c^{(2r-1)}$ has degree $2r-2$ with respect to the loop filtration and
\begin{align}\label{gr c}
\gr_{2r-2}c^{(2r-1)}=-2a_{r-1,+}.
\end{align}
Hence, $c^{(1)}, c^{(3)},\dots$ are algebraically independent.
\end{Lemma}
\begin{proof}
It is shown in \cite{Na22} that all the coefficients $c^{(r)}$ are central elements.
The proof there given in characteristic zero works as well in positive characteristic, and
\eqref{gr c} follows from \cite[Section VIII]{Na22}.
The final assertion follows because $a_{0,+}, a_{1,+},\dots$ are
algebraically independent in $\U(\fg)$.
\end{proof}
%%%%%%%%%%%%%%%%%%%%%%%%%%%%%%%%%%%%%%%%%%%%%%%%%%%%%%%
%%%%%%%%%%%%%%%%%%%%%%%%%%%%%%%%%%%%%%%%%%%%%%%%%%%%%%%
\subsection{The $p$-central elements}
Next, we introduce another family of central elements, which occur only in characteristic $p$.
Following \cite{PS21},
we define
\begin{equation}\label{eq:eta_i}
\eta_i =
\left(-\frac12\right)^i {\ad}^i t_{1,1}^{(2)}\big(t_{1,-1}^{(1)}\big)\quad i\geq 0,
\end{equation}
where $\ad^i t_{1,1}^{(2)}$ is the $i$th-power of the adjoint endomorphism $\ad t_{1,1}^{(2)}$.
Let $D=\frac{1}{2}\ad t_{1,1}^{(2)}$.
Then $\eta_0=t_{1,-1}^{(1)}$ and $\eta_i = (-D)^i(\eta_0)$ for $i\geq 1$.
We let
\begin{equation}\label{a(u)}
a(u)=1+\sum\limits_{r\geq 1}a^{(r)}u^{-r}:=1+\sum_{m\ge1}\frac{t_{1,1}^{(2m)}}{[u(u+1)]^m}\in \Yq[[u^{-1}]],
\end{equation}
and define the formal endomorphism
\begin{equation}\label{eq:Phi_D(s)}
\Phi_D(u):=(u-D)(u+D)^{-1}=1+2\sum_{r\ge1}(-1)^r D^r u^{-r}.
\end{equation}
In particular,
\begin{align*}
\Phi_D(u)(\eta_0)=\eta_0+2\sum_{r\ge1}\eta_r u^{-r}.
\end{align*}
\begin{Proposition}\label{prop:exchange-relation}
The following relation holds in $\Yq[[u^{-1}]]$:
\begin{align}\label{eq:exchange}
a(u)\Phi_D(u)(\eta_0)=\Phi_D(u+1)(\eta_0)a(u).
\end{align}
\end{Proposition}
\begin{proof}
In order to ease notation, we put in the following
\[
t_{1,1}^{\even}(u):=1+\sum_{m\geq 1}t_{1,1}^{(2m)} u^{-2m},
\qquad
\eta(u):=\sum_{i\geq 0}(-1)^i\eta_i u^{-i-1}.
\]
Thanks to \cite[Theorem 3.2]{Pol24},
we have
\[
\eta_i = (-1)^i \big(t_{1,-1}^{(i+1)} + \sum_{\substack{g_0+g_1+\dots+g_n = i+1 \\ g_1,\dots,g_n>0 \text{ and even}}} (-\frac{1}{2})^n (\sum_{k=0}^n \binom{n}{k} t_{1,1}^{(g_1)} \cdots t_{1,1}^{(g_k)} t_{1,-1}^{(g_0)} t_{1,1}^{(g_{k+1})} \cdots t_{1,1}^{(g_n)})\big).
\]
This is equivalent to the statement that
\[
\eta(u)=
\sum_{n\geq 0}
(-\frac{1}{2})^n
\sum_{k=0}^n
\binom{n}{k}
(t_{1,1}^{\even}(u)-1)^kt_{1,-1}(u)(t_{1,1}^{\even}(u)-1)^{n-k}.
\]
Application of the binomial expansion yields
\begin{align}\label{eq:T11eta}
t_{1,1}^{\even}(u)\eta(u)+\eta(u)t_{1,1}^{\even}(u)=2t_{1,-1}(u).
\end{align}
Then taking the even power part of \eqref{eq:T11eta}, we have that
\begin{align*}
[t_{1,1}^{\even}(u),\eta_0]=2\sum_{m\geq 1}t_{1,-1}^{(2m)}u^{-2m}=-t_{1,1}^{\even}(u)(\sum_{m\geq 1}\eta_{2m-1}u^{-2m})
-
(\sum_{m\geq 1}\eta_{2m-1}u^{-2m})t_{1,1}^{\even}(u),
\end{align*}
where the first equality follows from \eqref{eq:2}.
Replacing $u^2$ by $u(u+1)$ in the above identity gives
\[
[a(u),\eta_0]=-a(u)(\sum_{m\geq 1}\eta_{2m-1}[u(u+1)]^{-m})-(\sum_{m\geq 1}\eta_{2m-1}[u(u+1)]^{-m})a(u).
\]
For convenience, we set
\[
r(u):=\sum_{m\geq 1}\eta_{2m-1}{[u(u+1)]}^{-m}.
\]
Therefore,
\begin{align}\label{eq:x(u)eta_0r(u)}
[a(u),\eta_0]+a(u)r(u)+r(u)a(u)=0.
\end{align}
Since $\eta_i=(-D)^i(\eta_0)$, we may rewrite $r(u)$ as
\begin{align}\label{eq:r(u)}
r(u)=\frac{-[u(u+1)]^{-1}D}{1-[u(u+1)]^{-1}D^2}(\eta_0).
\end{align}
Observe that \(D(a(u))=0\). Using \eqref{eq:Phi_D(s)} and \eqref{eq:r(u)}, we obtain
\[
\begin{aligned}
&(u+D)(u+D+1)
\Bigl(
a(u)\Phi_D(u)(\eta_0)
-\Phi_D(u+1)(\eta_0)a(u)
\Bigr)
\\[2mm]
&\quad=
a(u)(u+D+1)(u-D)(\eta_0)
-(u+D)(u+1-D)(\eta_0)a(u)
\\[2mm]
&\quad=
a(u)\bigl(u(u+1)-D^2-D\bigr)(\eta_0)
-\bigl(u(u+1)-D^2+D\bigr)(\eta_0)a(u)
\\[2mm]
&\quad=
\bigl(u(u+1)-D^2\bigr)
\Biggl(
a(u)
\left(
1-\frac{D}{u(u+1)-D^2}
\right)(\eta_0)
\\
&\hspace{55mm}
-
\left(
1+\frac{D}{u(u+1)-D^2}
\right)(\eta_0)a(u)
\Biggr)
\\[2mm]
&\quad=
\bigl(u(u+1)-D^2\bigr)
\Bigl(
[a(u),\eta_0]
+a(u)r(u)
+r(u)a(u)
\Bigr).
\end{aligned}
\]
which is zero by \eqref{eq:x(u)eta_0r(u)}.
It follows that $a(u)\Phi_D(u)(\eta_0)
-\Phi_D(u+1)(\eta_0)a(u)=0$, as desired.
\end{proof}

We define a power series by the rule
\begin{align}
b(u):=1+\sum\limits_{r\geq 1}b^{(r)}u^{-r}:=a(u)a(u-1)\cdots a(u-p+1)\in\Yq[[u^{-1}]].
\end{align}
In view of \eqref{eq:1},
the order of the product on the right hand side here is irrelevant.
\begin{Lemma}\label{lemma-yr central}
All the elements $b^{(r)}$ belong to the center $Z(\Yq)$.
\end{Lemma}
\begin{proof}
In view of Lemma \ref{lemma:yq generators} and \eqref{eq:1},
it suffices to check that
\[
[b(u),\eta_0]=0.
\]
Since we are in characteristic $p$,
it follows that $b(u)=a(u+p-1)a(u+p-2)\cdots a(u)$.
We observe using \eqref{eq:exchange} repeatedly that
\begin{align*}
b(u)\Phi_D(u)(\eta_0)=&a(u+p-1)\cdots a(u)\Phi_D(u)(\eta_0)\\
=&a(u+p-1)a(u+p-2)\cdots a(u+1)\Phi_D(u+1)(\eta_0)a(u)\\
=&\cdots=\Phi_D(u+p)(\eta_0)b(u)=\Phi_D(u)(\eta_0)b(u).
\end{align*}
Hence, $[b(u),\Phi_D(u)(\eta_0)]=0$.
Note that, again by \eqref{eq:1},
$D(b(u))=0$.
This implies that
\[
 \Phi_D(u)([b(u),\eta_0])=[b(u),\Phi_D(u)(\eta_0)]=0.
\]
As $\Phi_D(u)$ is invertible,
we conclude that $[b(u),\eta_0]=0$.
\end{proof}
\begin{Theorem}\label{thm:p-center}
For $n\geq 1$, we have that $b^{(2np)}\in \cF_{2np-p} \Yq$ and
\begin{align}\label{gr b2np}
\gr_{2np-p} b^{(2np)}=-(b_{n,+}^p-b_{n',+}).
\end{align}
\end{Theorem}
\begin{proof}
We observe that $[u(u+1)]^{-m}=u^{-2m}(1+u^{-1})^{-m}$,
so that the definition \eqref{a(u)} implies that
\[
a^{(r)}\in\F_{r-1}\Yq,\quad \gr_{2n-1}a^{(2n)}=\gr_{2n-1}t_{1,1}^{(2n)}.
\]
We apply \cite[Lemma 2.9]{BT18} to see that
$b^{(2np)}\in \cF_{2np-p} \Yq$
and
\[
    b^{(2np)}\equiv (a^{(2n)})^p-a^{(2np-p+1)} \quad \mod \cF_{2np-p-1}\Yq.
\]
Our assertion now follows from the fact that $\gr_{2n-1}t_{1,1}^{(2n)}=-b_{n,+}$, remembering \eqref{abmn+-}.
\end{proof}
%%%%%%%%%%%%%%%%%%%%%%%%%%%%%%%%%%%%%%%%%%%%%%%%%%%%%%%
%%%%%%%%%%%%%%%%%%%%%%%%%%%%%%%%%%%%%%%%%%%%%%%%%%%%%%%
\subsection{Main Theorem}
Now we can state and prove our main results.
We have already defined the Harish-Chandra center $Z_{\HC}(\Yq)$ in
Section \ref{section:HC center}.
We also need one more family of elements:
recalling \eqref{c(u)},
we put
\begin{align}\label{dm}
d_m:=-\frac{1}{2}\big((c^{(2m+1)})^p-c^{(2mp+1)}\big),\quad m\geq 0.
\end{align}
From the definition, the element $d_m$ belongs to the Harish-Chandra center $Z_{\HC}(\Yq)$.
Moreover, Lemma \ref{lemma:hc center} implies that $d_m\in \cF_{2mp}\Yq$ and
\begin{align}\label{gr dm}
\gr_{2mp} d_m=a_{m,+}^p-a_{m',+}.
\end{align}
We define the {\it $p$-center} $Z_p(\Yq)$ of $\Yq$ to be the subalgebra generated by
\[
\{d_m;~m\geq 0\}\cup \{b^{(2np)};~n\geq 1\}.
\]
Note by \eqref{gr b2np} and \eqref{gr dm} that $\gr Z_p(\Yq)$ may be identified with the $p$-center $Z_p(\fg)$ of $\U(\fg)$ from \eqref{p-center}.

\begin{Theorem}\label{thm:center}
The center $Z(\Yq)$ is generated by $Z_{\HC}(\Yq)$ and $Z_p(\Yq)$. Moreover:
\begin{enumerate}
\item $Z_{\HC}(\Yq)$ is the free polynomial algebra generated by
$\{c^{(2r-1)};\, r>0\}$;
\item $Z_p(\Yq)$ is the free polynomial algebra generated by
\[
\{d_m;~m\geq 0\}\cup \{b^{(2np)};~n\geq 1\};
\]
\item $Z(\Yq)$ is the free polynomial algebra generated by
\[
\{c^{(2r-1)};\, r>0\} \cup \{b^{(2np)};\, n\geq 1\};
\]
\item $Z_{\HC}(\Yq) \cap Z_p(\Yq)$ is the free polynomial algebra generated by the set $\{d_m;~m\geq 0\}$.
\end{enumerate}
\end{Theorem}
\begin{proof}
(1) This is Lemma \ref{lemma:hc center}.

(2) The given elements generate $Z_p(\Yq)$ by the definition.
In view of \eqref{gr dm} and \eqref{gr b2np},
they are lifts of the algebraically independent generators of the $p$-center of the associated graded algebra from \eqref{p-center},
so the assertion follows.

(3) Let $Z$ be the subalgebra of $Z(\Yq)$ generated by the given elements.
We have that
\begin{align}\label{main theorem subset}
\gr Z\subseteq \gr Z(\Yq)\subseteq Z(\gr \Yq)=Z(\fg).
\end{align}
We have seen already that generators of $Z$ are lifts of the algebraically independent
generators of $Z(\fg)$ from \eqref{generator of Zg}.
Hence, they are algebraically independent and
equality holds everywhere in \eqref{main theorem subset}. This implies that $Z=Z(\Yq)$.

(4) This follows directly from (1)-(3).
\end{proof}
\iffalse
\begin{Remark}
An alternative set of generators for the center $Z(\Yq)$ can be obtained using the central elements introduced in \cite[Lemma 5.1]{PS21}.
With the notation of \eqref{eq:eta_i}, set
\[
z_m:=\frac{1}{2}[\eta_0,\eta_{2m}],\qquad m\ge 0.
\]
The proof of their centrality in \cite{PS21} works equally well in positive characteristic.
Moreover, \eqref{assign} and \eqref{eq:eta_i} imply that
\[
z_m\in \cF_{2m}\Yq, \qquad \gr_{2m} z_m = a_{m,+}.
\]
Indeed,
\[
\gr_{2m}\eta_{2m}
=
\left(\frac12\ad b_{1,+}\right)^{2m}(a_{0,-})
=a_{m,-},
\]
and hence
\[
\gr_{2m}z_m
=\frac12[a_{0,-},a_{m,-}]
=a_{m,+}.
\]
Combining Theorem~\ref{thm:p-center} with the argument used in the proof of Theorem~\ref{thm:center}(3), we conclude that $Z(\Yq)$ is freely generated by
\[
\{z_m \mid m \geq 0\} \cup \{b^{(2np)} \mid n \geq 1\}.
\]
In particular, define
\[
Z_{\mathrm{HC}}^{\mathrm{PS}}(\Yq) := \Bbbk[z_m \mid m \geq 0].
\]
Then $Z(\Yq)$ is generated by $Z_{\mathrm{HC}}^{\mathrm{PS}}(\Yq)$ and $Z_p(\Yq)$.
\end{Remark}
\fi

\begin{Remark}\label{rem:alternative-p-center}
\textup{(1)}
We may also define a power series associated with the
$+$-family of $p$-central elements.
Recall that the Harish-Chandra center
$Z_{\mathrm{HC}}(\Yq)$ is generated by the odd coefficients
of the quantum Berezinian $c(u)$
(see Section~\ref{section:HC center}).
We let
\[
\widetilde{c}(u)
:=
1+\sum_{m\geq 0}c^{(2m+1)}u^{-(2m+1)}
\in \Yq[[u^{-1}]]
\]
and define
\[
bc(u)
=
\sum_{r\geq 0}bc^{(r)}u^{-r}
:=
\widetilde{c}(u)\widetilde{c}(u-1)\cdots
\widetilde{c}(u-p+1).
\]
Since every coefficient $c^{(2m+1)}$ belongs to the center
$Z(\Yq)$, all coefficients of $\widetilde c(u)$ are central.
Recall from Lemma~\ref{lemma:hc center} that
\[
c^{(2m+1)}\in \cF_{2m}\Yq,
\qquad
\gr_{2m}c^{(2m+1)}
=
-2a_{m,+}.
\]
Hence \cite[Lemma~2.9]{BT18} gives directly
\[
bc^{((2m+1)p)}\in\cF_{2mp}\Yq
\]
and
\[
\gr_{2mp}bc^{((2m+1)p)}=\bigl(\gr_{2m}c^{(2m+1)}\bigr)^p-\gr_{2mp}c^{(2mp+1)}=-2(a_{m,+}^p-a_{m',+}).
\]
Hence the elements $-\frac{1}{2} bc^{((2m+1)p)}$
provide alternative lifts of the $p$-central elements
$a_{m,+}^{p}-a_{m',+}$ of $\U(\mathfrak g)$.

\textup{(2)}
By \textup{(1)} and Theorem~\ref{thm:p-center},
we obtain an alternative construction of the $p$-center
of $\Yq$, denoted by $\widetilde{Z}_p(\Yq)$,
which is the free polynomial algebra generated by
\[
\{bc^{((2m+1)p)}\mid m\geq 0\}
\cup
\{b^{(2np)}\mid n\geq 1\}.
\]
Moreover, we have
\[
\gr\widetilde{Z}_p(\Yq)=Z_p(\mathfrak g).
\]
It follows from Theorem~\ref{thm:center} that
$Z(\Yq)$ is generated by $Z_{\mathrm{HC}}(\Yq)$
and $\widetilde{Z}_p(\Yq)$.

\textup{(3)}
The results in \cite[Theorem~3.4 and Corollary~3.5]{CH26}
imply that the central elements introduced by Poletaeva and
Serganova and the odd coefficients of Nazarov's
quantum Berezinian generate the same subalgebra.
The proof there given in characteristic zero works as well in positive characteristic.
Accordingly,
\[
Z_{\mathrm{HC}}(\Yq)
=
\kk[Z_{2m}\mid m\geq 0],
\]
where
\[
Z_{2m}:=\frac12[\eta_0,\eta_{2m}],
\qquad m\geq 0.
\]
Theorem~\ref{thm:center}\textup{(3)} then yields that
$Z(\Yq)$ is the free polynomial algebra generated by
\[
\{Z_{2m}\mid m\geq 0\}
\cup
\{b^{(2np)}\mid n\geq 1\}.
\]
\end{Remark}

\bigskip
\noindent
{\textbf{Acknowledgment}}\\
This work is supported by the
National Natural Science Foundation of China (12671035),
and the Natural Science Foundation of
Hubei Province (2025AFB716).
\\
\\
{\textbf{Author Declarations}}\\
\\
\textbf{Conflict of interest}\\
The authors have no conflicts to disclose.
\\
\\
{\textbf{Data Availability}}\\
Data sharing is not applicable to this article as no new data were created or analyzed  in this study.
%%%%%%%%%%%%%%%%%%%%%%%%%%%%%%%%%%%%%%%%%%%%%%%%%%%%%%%%%%%%%%
%%%%%%%%%%%%%%%%%%%%%%%%%%%%%%%%%%%%%%%%%%%%%%%%%%%%%%%%%%%%%%
%%%%%%%%%%%%%%%%%%%%%%%%%%%%%%%%%%%%%%%%%%%%%%%%%%%%%%%%%%%%%%

\end{document}